\documentclass[11pt]{amsart}

\usepackage{amssymb}
\usepackage[T1]{fontenc}
\usepackage{lmodern,microtype}
\input{glyphtounicode}
\usepackage{graphicx,tikz,placeins,needspace}
\usetikzlibrary{arrows.meta,positioning,calc}
\usepackage[hidelinks]{hyperref}
\newtheorem{theorem}{Theorem}[section]

\newtheorem{lemma}[theorem]{Lemma}
\newtheorem{corollary}[theorem]{Corollary}

\theoremstyle{definition}

\theoremstyle{remark}
\newtheorem{remark}[theorem]{Remark}

\newcommand{\g}{\operatorname{gcd}}

\numberwithin{equation}{section}
\allowdisplaybreaks

\hypersetup{pdftitle={Sharp $\Lambda(4)$ for squares},pdfauthor={Ciprian Demeter}}
\title[Sharp $\Lambda(4)$ for squares]
{Sharp $\Lambda(4)$ for squares}
\author{Ciprian Demeter}
\address{Department of Mathematics, Indiana University,
	831 East 3rd St., Bloomington, IN 47405}
\email{demeterc@iu.edu}
\thanks{The author is partially supported by NSF grant DMS-2349828.}
\date{}

\begin{document}
	\begin{abstract}
	Let $e(t)=e^{2\pi i t}$.	
	We prove that the truncated squares $S_N=\{1, 2^2,\ldots,N^2\}$ have $\Lambda(4)$ constant of order $\sim (\log N)^{1/4}$.	
	\end{abstract}
	\maketitle

	\section{Introduction and proof overview}\label{sec:intro}
	Following \cite{B}, we write
	$$K_4(S_N)=\sup_{\|a_n\|_2=1}\|\sum_{n=1}^Na_ne(n^2t)\|_{L^4([0,1])}.$$
	In (1.9) of \cite{B} it is proved that
	$$(\log N)^{1/4}\lesssim K_4(S_N)\lesssim e^{\frac{O(\log N)}{\log\log N}}.$$
	Bourgain also states that {\em Refining these estimates is an interesting question}.
	Conjecture 16 in \cite{CG} cautiously asks for the upper bound $K_4(S_N)\lesssim (\log N)^{\delta}$, for some  $\delta>0$.
	
	We prove the sharp estimate. 
	\begin{theorem}
	For each $N\ge 2$ 
	$$K_4(S_N)\sim (\log N)^{1/4}.$$	
	\end{theorem}
	The lower bound $\sim (\log N)^{1/4}$ is easily seen to hold for constant coefficients. We will prove that the same logarithmic factor is an upper bound for all coefficients. The proof is elementary. We briefly describe its main steps. 
	
	 Let us fix $X\lesssim N$ and $a_n$, $X\le n\le 2X$, with $\|a_n\|_2=1$. We prove that 
	 $$\|\sum_{n=X}^{2X}a_ne(n^2t)\|_{L^4([0,1])}\lesssim (\log N)^{1/4}.$$
	The nature of $L^4$ allows us to assume all $a_n$ are real and  positive.  Moreover, since 
	\begin{equation}
	\label{dckjhdfvuif gutrihoptyij]670i}
	\|\sum_{n=X}^{2X}a_ne(n^2t)\|_{L^4([0,1])}^4=\sum_{x^2+y^2=u^2+v^2}a_xa_ya_ua_v,
	\end{equation}
	we will only consider ordered quadruples $(x,y,u,v)$ with $x^2+y^2=u^2+v^2$, and will refer to them as {\em solutions}. Write their contribution as
	$$w_{x,y,u,v}=a_xa_ya_ua_v.$$	
	A solution is called  nontrivial if $\{x,y\}\not=\{u,v\}$. The contribution to \eqref{dckjhdfvuif gutrihoptyij]670i} from trivial solutions is easily seen to be  $O(1)$. Call $S$ the nontrivial solutions.  It remains to prove that
	\begin{equation}
	\label{7}
	\sum_{(x,y,u,v)\in S}w_{x,y,u,v}\lesssim \log N.
	\end{equation}    
	
	Given a prime $p$ and integers $j,b,c\ge 1$ we write
	$$\psi_{p,j}(b,c)=1_{p^j|b-c}-1_{p^j|b+c}.$$
	For positive integers $b,c,d,f$ with either $b\not=c$ or $d\not=f$ we write
	$$K(b,c,d,f)=\sum_{p\text{ prime}}(\log p)\sum_{j\ge 1}\psi_{p,j}(b,c)\psi_{p,j}(d,f).$$
	Note that the sum is finite.  
	If $(b-c)(b+c)=(d-f)(d+f)$, the quantity $K(b,c,d,f)$ measures  how much two representations of the same square difference agree about where the prime powers occur.
	
	We prove two inequalities. First, we prove an estimate where each nontrivial solution is counted with  logarithmic multiplicity $K$
	\begin{equation}
	\label{9}
	\sum_{(x,y,u,v)\in S}w_{x,y,u,v}[K(x,u,v,y)+K(x,v,u,y)]\ge -4\log N.
    \end{equation}
	Second, if $(x,y,u,v)\in S$  then
	$$K(x,u,v,y)+K(x,v,u,y)\le -\log(3/2),$$
	and thus 
	\begin{equation}
		\label{10}
		\sum_{(x,y,u,v)\in S}w_{x,y,u,v}[K(x,u,v,y)+K(x,v,u,y)]\le -\log(3/2)\sum_{(x,y,u,v)\in S}w_{x,y,u,v}.
	\end{equation}	
	Combining the two inequalities shows that
	$$\sum_{(x,y,u,v)\in S}w_{x,y,u,v}\lesssim \log N.$$
	 Equivalently, if $X\lesssim N$
	\begin{equation}
	\label{6}
	\|\sum_{n=X}^{2X-1}a_ne(n^2t)\|_{L^4([0,1])}^2\lesssim (\log N)^{1/2}\|a_n\|^2_{l^2(\{X,\ldots,2X-1\})}.
	\end{equation}
	Standard bi-orthogonality extends the bound to all solutions. Indeed
	$$\|\sum_{n=1}^Na_ne(n^2t)\|_{L^4([0,1])}^2\lesssim \sum_{1\le X\le N\atop{X\text{ power of }2}}\|\sum_{n=X}^{2X-1}a_ne(n^2t)\|_{L^4([0,1])}^2.$$

	The detailed argument for \eqref{9} and \eqref{10} is presented in the next section. The same argument proves the following result,  a conjecture from \cite{CC}, restated as Conjecture 19 in \cite{CG}. Details are left to the reader.
	\begin{theorem}
	\label{echgryfopewfoio}
	Let $\alpha<1$. Then
	$$\sup_{\|a_n\|_2=1}\|\sum_{n=N}^{N+N^\alpha}a_ne(n^2t)\|_{L^4([0,1])}\lesssim C_\alpha .$$
	$C_\alpha$ may be taken $(1-\alpha)^{-1/4}$.
	\end{theorem}
	\begin{remark}
	Rudin \cite{R} has famously asked if the $\Lambda(p)$ constant  for squares is $O_p(1)$, for $2<p<4$. Our methods here are insufficient to address that question.
	\end{remark}
	
	\section{The full argument for \eqref{9} and \eqref{10}}
	We rely on the notation from the introduction. In particular, we fix $X$,  $a_n\ge 0$ for $X\le n\le 2X$ and $\|a_n\|_2=1$.
	
    We also write $exp(T)=e^T$ and make the convention that the greatest common divisor $\g(a,b)$ of two (not necessarily positive) integers is $\g(|a|,|b|)$, thus always positive. The numbers  $x,y,u,v$ will always be positive integers. We prove a series of lemmas.
	\begin{lemma}
	\label{1}
	If $x^2-u^2=v^2-y^2=m\not=0$ then
	$$exp(K(x,u,v,y))=\frac{\g(x-u,y-v)\g(x+u,y+v)}{\g(x-u,y+v)\g(x+u,y-v)}.$$
	Also,
	\begin{equation}
	\label{cj hgfdcui jhutrifp[ tp9hiy 0h9i7-}
	0\le K(x,y,x,y)\le \log|x^2-y^2|.
\end{equation}
	\end{lemma}  
	\begin{proof}
	We first note that for integers $A,B$ (not both equal to zero) we have 
	$$\sum_{p}\sum_{j\ge 1\atop{p^j|A,\;p^j|B}}\log p=\log(\g(A,B)).$$
	It then suffices to apply this formula to each of the four terms below
	$$K(x,u,v,y)=$$$$\sum_p(\log p)[\sum_{j\ge 1\atop{p^j|x-u,\;p^j|v-y}}1+\sum_{j\ge 1\atop{p^j|x+u,\;p^j|v+y}}1-\sum_{j\ge 1\atop{p^j|x-u,\;p^j|v+y}}1-\sum_{j\ge 1\atop{p^j|x+u,\;p^j|v-y}}1].$$
	Finally, since $|\psi_{p,j}|\le 1$ we have
	$$0\le K(x,y,x,y)=\sum_{p,j\atop{p^j|x^2-y^2}}(\log p)\psi_{p,j}(x,y)^2\le \sum_{p,j\atop{p^j|x^2-y^2}}(\log p)=\log |x^2-y^2|.$$
	\end{proof}
We now prove \eqref{9}.	
 \begin{lemma}
 \label{2}	
 We have 
 $$
 \sum_{(x,y,u,v)\in S}w_{x,y,u,v}[K(x,u,v,y)+K(x,v,u,y)]\ge -4\log N.$$
 \end{lemma}
 \begin{proof}
 Organize the solutions in $S$ according to the value
 $$m=x^2-u^2=v^2-y^2.$$
 For each $m\not=0$
$$\sum_{(x,y,u,v)\atop{m=x^2-u^2=v^2-y^2}}w_{x,y,u,v}K(x,u,v,y)=\sum_{p,j\atop{p^j|m}}(\log p)\left(\sum_{b^2-c^2=m}a_ba_c\psi_{p,j}(b,c)\right)^2.$$ The key is that right-hand side is $\ge 0$. Summing over $m\not=0$ we find
$$\sum_{m\not=0}\sum_{(x,y,u,v)\atop{m=x^2-u^2=v^2-y^2}}w_{x,y,u,v}K(x,u,v,y)\ge 0.$$
We caution that the sum on the left includes trivial solutions (not in $S$) of the form $(x,y,y,x)$ with $x\not=y$. By \eqref{cj hgfdcui jhutrifp[ tp9hiy 0h9i7-} their contribution is 
$$D=\sum_{1\le x,y\le N\atop{x\not=y}}w_{x,y,y,x}K(x,y,x,y)\le \sum_{1\le x,y\le N\atop{x\not=y}}w_{x,y,y,x}\log(|x^2-y^2|)$$$$ \le \|a_n\|_2^4\log(N^2)=2\log N.
$$
Combining these two inequalities leads to 
$$
\sum_{(x,y,u,v)\in S}w_{x,y,u,v}K(x,u,v,y)\ge -2\log N.$$
The same estimate applies to the other term.
 \end{proof}
 \begin{lemma}
 \label{3} Let $(x,y,u,v)\in S$. Assume $x>u$. There are unique positive integers $g,h,k,l$ such that $\g(k,l)=1$ and
 $$\begin{cases}x-u=gk\\v-y=gl\\x+u=hl\\v+y=hk\end{cases}.$$
 They satisfy $h>g$ and $k\not=l$. Conversely, any such parameters for which these equations give positive integers $x,y,u,v$ yield a nontrivial solution. 
 \end{lemma}
 \begin{proof}
 Take $g=\g(x-u,v-y)$, which determines $k$ and $l$. Then take $h=(x+u)/l=(v+y)/k$. The process can be reversed. 
 \end{proof}
 Here is the more substantial component of the argument, which justifies our earlier use of two $K$-terms.  
\begin{lemma}
\label{4}
For each $(x,y,u,v)\in S$ we have
$$exp(K(x,u,v,y)+K(x,v,u,y))=\eta\frac{|xy-uv|}{xy+uv},$$
with $\eta\in\{1/4,1,4\}.$
\end{lemma}	
\begin{proof}
By symmetry, we may assume $x>u$. Let $g,l,h,k$ be the parameters in Lemma \ref{3}. We apply Lemma \ref{1} to get
$$exp(K(x,u,v,y))=\frac{gh}{kl\g(g,h)^2}.$$
Solving for $x,y,u,v$ leads to 
$$\begin{cases}2(x-v)=(l-k)(h-g)\\2(x+v)=(l+k)(h+g)\\2(u-y)=(l-k)(h+g)\\2(u+y)=(l+k)(h-g)\end{cases}.$$
We apply Lemma \ref{1} again to get
$$exp(K(x,v,u,y))=\frac{|l^2-k^2|}{h^2-g^2}\left(\frac{\g(h-g,h+g)}{\g(l-k,l+k)}\right)^2.$$
Multiplying the two formulas and using $2(xy-uv)=gh(k^2-l^2)$ and $2(xy+uv)=kl(h^2-g^2)$ gives 
$$exp(K(x,u,v,y)+K(x,v,u,y))$$$$=\frac{|xy-uv|}{xy+uv}\left(\frac{\g(h-g,h+g)}{\g(g,h)\g(l-k,l+k)}\right)^2.$$
It remains to prove that the factor in parentheses is  $1/2$, $1$ or $2$. This follows from the general observation that for each pair of unequal coprime  positive integers $r,s$, the number $\g(r-s,r+s)$ divides both $2r$ and $2s$, so it is either 1 or 2. We apply this first to $r=h/\g(g,h)$ and $s=g/\g(g,h)$, and then with $r=l$ and $s=k$. 
\end{proof}	
We are now ready to verify \eqref{10}.
\begin{corollary}
If $(x,y,u,v)\in S$  then
$$K(x,u,v,y)+K(x,v,u,y)\le -\log(3/2).$$
\end{corollary}
\begin{proof}
Recall that and $X\le x,y,u,v\le 2X$.	
Let $L=\max\{|x-y|,|u-v|\}$. Since $2(xy-uv)=(u-v)^2-(x-y)^2$,	we have that $2|xy-uv|\le L^2$. 
Similarly, $xy+uv\ge 2X^2+XL$, since both $xy$ and $uv$ are at least $X^2$, while one of them must be at least $X(X+L)$.

From Lemma \ref{4} we find that 
$$exp(K(x,u,v,y)+K(x,v,u,y))\le \frac{2L^2}{2X^2+XL}.$$
Since $L\le X$, the upper bound is at most $2/3$.
\end{proof}

\section*{Use of artificial intelligence}The skeleton of the argument was discovered with the help of ChatGPT 6.2 Astra. The author rewrote the argument according to his own taste.

	\end{document}